\ifdefined\pdfminorversion
\fi
\documentclass[11pt,reqno,oneside]{amsart}
\usepackage[T1]{fontenc}
\usepackage{lmodern,amssymb,mathtools,microtype,xcolor}
\usepackage[letterpaper,textwidth=6.59in,textheight=9.43in,centering,footskip=23pt]{geometry}
\usepackage[colorlinks=true,citecolor=blue,linkcolor=blue,urlcolor=black,
  bookmarksnumbered=true,pdfdisplaydoctitle=true]{hyperref}
\hypersetup{pdftitle={Positively curved metrics on S² × S² via second variation},
  pdfauthor={Fuquan Fang and Yunhui Wu},
  pdfsubject={2020 Mathematics Subject Classification: 53C20, 53C21},
  pdfkeywords={Positive sectional curvature, Hopf problem, second variation}}
\newtheorem{theorem}{Theorem}
\newtheorem{proposition}{Proposition}[section]
\newtheorem{lemma}[proposition]{Lemma}
\newcommand{\R}{\mathbb R}
\newcommand{\SO}{\mathrm{SO}(3)}
\newcommand{\Gr}{\operatorname{Gr}_2}
\newcommand{\Z}{\mathcal Z}
\newcommand{\F}{\mathcal F}
\newcommand{\B}{\mathcal B}
\newcommand{\V}{\mathcal V}
\newcommand{\ang}[2]{\langle #1,#2\rangle}
\newcommand{\rd}{\mathrm{rd}}
\newcommand{\Hess}{\operatorname{Hess}}
\newcommand{\Span}{\operatorname{span}}
\newcommand{\tilh}{\widetilde h}
\newcommand{\tilk}{\widetilde k}
\newcommand{\Rm}{\mathcal R}

\allowdisplaybreaks[1]

\title[Positively curved metrics on the product of two spheres]
 {Positively curved metrics on $S^2\times S^2$ via second variation}
\author{Fuquan Fang}
\address[Fuquan Fang]{School of Mathematical Sciences, Capital Normal University,
Beijing 100048, China}
\email{ffang@nankai.edu.cn}
\author{Yunhui Wu}
\address[Yunhui Wu]{Yau Mathematical Sciences Center and Department of
Mathematical Sciences, Tsinghua University, Beijing 100084, China}
\email{yunhui\_wu@tsinghua.edu.cn}
\date{}
\begin{document}
\begin{abstract}
We give a second-variational proof that $S^2\times S^2$ admits a metric of
positive sectional curvature, a result first announced by Brendle and Hung
in answer to the well-known Hopf problem. Moreover, we provide an explicit
metric on $S^2\times S^2$ with positive sectional curvature.
\end{abstract}
\maketitle
\setlength{\abovedisplayskip}{4.3pt plus 2pt minus 2pt}
\setlength{\belowdisplayskip}{\abovedisplayskip}
\setlength{\abovedisplayshortskip}{1pt plus 1pt}
\setlength{\belowdisplayshortskip}{3pt plus 2pt minus 2pt}

\vspace{-1.1\baselineskip}
\section*{Introduction}

Let $M=S^2\times S^2$. A well-known question of Hopf asks whether
$M$ admits a metric of positive sectional curvature. It appears as
Problem~I in Chern's address at the 1970 ICM in Nice \cite[p.~45]{Chern}
and as Problem~1 in Yau's list of 120 problems \cite[p.~670]{Yau}.

Brendle and Hung \cite[Theorem~1.1]{BH} answered Hopf's question
affirmatively by deforming the Cheeger--M\"uter metric $g_0$ to third
order, using \emph{Mathematica} for some of the computations.
We give a proof by second variation, starting from a family of
quotient metrics $g_\epsilon$ defined below.

Let $\Gr(TM)$ denote the bundle of tangent two-planes of $M$
and $\sec_g(\Pi)$ the sectional curvature of $\Pi$ with respect to $g$.

\begin{theorem}\label{th:main}
There exist positive constants $b,c,\epsilon_0$ and a smooth family of
metrics $g_{\epsilon,t}$, quadratic in $t$ with $g_{\epsilon,0}=g_\epsilon$,
such that for every $\Pi\in\Gr(TM)$,
\[
 \sec_{g_{\epsilon,t}}(\Pi)\ge b\epsilon^2t^2
 \qquad\text{if }\ 0<\epsilon<\epsilon_0,\quad 0<|t|<c\epsilon^2.
\]
In particular, $S^2\times S^2$ admits a metric of positive sectional curvature.
\end{theorem}

In Section~\ref{sec:example} we give an explicit formula for the positively curved metric $g_{r,r^3}$ ($0<r\ll1$).

\subsection*{The deformation}
Let $g_{\rd}$ be the product of the unit round metrics on $M$.
We identify the Lie algebra
$\mathfrak{so}(3)$ of real skew-symmetric $3\times3$ matrices with
$\R^3$ by $v\mapsto\widehat v$, where $\widehat v(x)=v\times x$.
Then $[\widehat u,\widehat v]=\widehat{u\times v}$. For $|\epsilon|<1$ put
$A_\epsilon=I+\epsilon A$, $A=\left(\begin{smallmatrix}0&0&1\\0&0&0\\1&0&0\end{smallmatrix}\right)$.
Give $\SO$ the left-invariant metric $\sigma_\epsilon$ with value
$\ang{A_\epsilon^{-1}\cdot}{\cdot}$ at the identity, where
$\ang{\cdot}{\cdot}$ denotes the Euclidean inner product.
Let $2g_\epsilon$ be the quotient metric of
$(M,g_{\rd})\times(\SO,\sigma_\epsilon)$ under the map
\begin{equation}\label{eq:sub}
 \pi(p,O)=O^{-1}p=(O^{-1}p_1,O^{-1}p_2),\qquad p=(p_1,p_2).
\end{equation}
For $\epsilon=0$ the metric $\sigma_0$ is bi-invariant and $g_0$
is the Cheeger--M\"uter metric.

For $a\in\R^3$ and $p=(p_1,p_2)\in M$, set
\[
 V_a(p)=(a\times p_1,a\times p_2),\qquad
 J_a(p)=(a\times p_1,-a\times p_2).
\]
For fixed $a$, the fields $V_a$ and $J_a$ generate simultaneous
and opposite rotations of the two spheres, respectively. We also
allow $a$ to vary with $p$.
For a vector field $V$ and one-forms $\alpha,\beta$ write
\[
 V^\flat=g_\epsilon(V,\cdot),\qquad
 \alpha^2=\alpha\otimes\alpha,\qquad
 \alpha\odot\beta=\tfrac12(\alpha\otimes\beta+\beta\otimes\alpha).
\]

Put $w=\ang{p_1}{p_2}$. For $v\in\R^3$ define
\begin{equation}\label{eq:tensors}
 h_v=V_{p_1+p_2}^\flat\odot V_v^\flat-J_{p_1+p_2}^\flat\odot J_v^\flat,\qquad
 k_v=f(w)(V_v^\flat)^2,\qquad f(w)=-\frac{3(1-w)^2}{4(2-w)}.
\end{equation}
Both tensors depend on $\epsilon$ through the duals. The choice
of $f$ comes from \eqref{eq:choice} (\emph{cf.}~Lemma~\ref{le:fixed}).

For $v=(\sqrt2,1,0)$, $d=(2\sqrt2,-1,0)$ and $\lambda>0$, set
\begin{equation}\label{eq:family}
 g_{\epsilon,t}=g_\epsilon+\epsilon t h_v+(\epsilon t)^2k_v
                    -\lambda t^2(J_d^\flat)^2 .
\end{equation}
We prove Theorem~\ref{th:main} for every sufficiently small fixed $\lambda>0$.

Apart from O'Neill's curvature formula for Riemannian submersions,
the proof of Theorem~\ref{th:main} is elementary and requires only
an undergraduate background in linear algebra, calculus and \mbox{differential geometry}.

\section{The geometry of the quotient}\label{sec:geometry}

Write $\widetilde g_\epsilon=g_{\rd}\oplus\sigma_\epsilon$.
The fibers of \eqref{eq:sub} are the orbits of the isometric diagonal
action by rotations on $M$ and left translations on $\SO$. The infinitesimal action and its $g_{\rd}$-adjoint are
\[
 \V_p a=V_a(p),\qquad \V_p^*u=p_1\times u_1+p_2\times u_2
 \qquad(u=(u_1,u_2)\in T_pM).
\]
At $(Op,O)$ identify $(Ou,O\widehat\xi)$ with $(u,\xi)\in T_pM\times\R^3$.
Differentiating $\pi(Op(s),Oe^{s\widehat\xi})=e^{-s\widehat\xi}p(s)$ with
$p(0)=p$ and $p'(0)=u$ gives
\[
 d\pi(u,\xi)=u-\V_p\xi,\qquad
 \widetilde g_\epsilon\big((u,\xi),(\V_p a,a)\big)=\ang{\V_p^*u+A_\epsilon^{-1}\xi}{a}.
\]
The vectors $(\V_p a,a)$ span $\ker d\pi$, so $\widetilde u=(u,-A_\epsilon\V_p^*u)$
is horizontal. Since $(Z,0)$ differs from the horizontal lift of $Z$ by a
vertical vector, pairing it with $\widetilde u$ gives
\begin{equation}\label{eq:metric}
 d\pi\,\widetilde u=C_\epsilon u,\qquad C_\epsilon:=I+\V_p A_\epsilon\V_p^*,
 \qquad 2g_\epsilon(Z,C_\epsilon u)=g_{\rd}(Z,u).
\end{equation}
In particular $C_\epsilon$ is self-adjoint for $g_{\rd}$, with
$I\le C_\epsilon\le(3+2|\epsilon|)I$ since $|\V_p a|_{g_{\rd}}^2\le2|a|^2$.

To describe the planes of zero sectional curvature, consider
\[
 \F=\{(p,[n])\in M\times\mathbb{RP}^2:n\perp p_1,p_2\},
 \qquad [n]=\R n .
\]
Projection to $[n]$ makes $\F$ a torus bundle with fiber
$\Gamma_n\times\Gamma_n$, where $\Gamma_n=S^2\cap n^\perp$.
A local orthonormal frame of $n^\perp$ trivializes both circles.
For $|n|=1$ put
\[
 r_i=n\times p_i,\qquad
 \Pi_\epsilon(p,n)=C_\epsilon\Span\{(r_1,0),(0,r_2)\},\qquad W(n)=(An)\times n .
\]

\begin{lemma}\label{le:flats}
For each unit $n_0\perp p_1,p_2$ there is a totally geodesic flat
$q(a,b)$ with $q(0,0)=p$ and tangent plane $\Pi_\epsilon(q,n(s))$,
where $s=a+b$, $n(0)=n_0$ and $n'=\epsilon W(n)$.
The fields $X=q_a+q_b$ and $Y=q_b-q_a$ are parallel and satisfy
\begin{equation}\label{eq:motion}
 g_\epsilon(X,X)=1+2\ang{A_\epsilon n}{n},\qquad
 g_\epsilon(X,Y)=0,\qquad g_\epsilon(Y,Y)=1 .
\end{equation}
\end{lemma}

\begin{proof}
Let $\gamma_i(\theta)=e^{\theta\widehat n_0}p_i$ be the unit-speed great circles
and let $O(s)$ be the $\sigma_\epsilon$-geodesic with $O(0)=I$ and
$O'(0)=-\widehat{A_\epsilon n_0}$. Set
\[
 \widetilde q(a,b)=(\gamma_1(a),\gamma_2(b),O(s)),\qquad
 q=(q_1,q_2)=\pi(\widetilde q),\qquad n(s)=O(s)^{-1}n_0 .
\]
Write $\widehat\xi=O^{-1}O'$. Since $O^{-1}\gamma_i'=n\times q_i=:r_i$,
at $(Oq,O)$ we have
\[
 \widetilde q_a=(\gamma_1'(a),0,O'(s))\longleftrightarrow ((r_1,0),\xi),\qquad
 \widetilde q_b=(0,\gamma_2'(b),O'(s))\longleftrightarrow ((0,r_2),\xi).
\]
Now $\V_q^*(r_1,0)=q_1\times r_1=n=q_2\times r_2=\V_q^*(0,r_2)$.
Thus both horizontality conditions reduce to $\xi(s)=-A_\epsilon n(s)$.
As this depends only on $s$, it suffices to check it along
$s\mapsto\widetilde q(s,0)$. This product geodesic is initially horizontal
by the choice of $O'(0)$, hence horizontal throughout. Indeed, horizontal
lifts of minimizing geodesics minimize length since $\pi$ does not increase
lengths. By uniqueness, every initially horizontal geodesic is locally such a lift.

By \eqref{eq:metric} and differentiation of $On=n_0$,
\[
 q_a=d\pi\,\widetilde q_a=C_\epsilon(r_1,0),\quad
 q_b=d\pi\,\widetilde q_b=C_\epsilon(0,r_2),\quad
 n'=-\xi\times n=(A_\epsilon n)\times n=\epsilon W(n).
\]
Since $C_\epsilon$ is invertible, $q$ is an immersion with the stated tangent planes.
Straight lines map under $\widetilde q$ to horizontal product geodesics,
hence under $q$ to geodesics. The directions $(1,0),(0,1),(1,1)$ give
\[
 \nabla_{q_a}q_a=\nabla_{q_b}q_b=0,\qquad
 \nabla_{q_a}q_b+\nabla_{q_b}q_a=0 .
\]
Torsion freeness makes the two mixed derivatives equal. Thus $q_a,q_b$
are parallel and the surface is totally geodesic and flat. Since
$|O'|_{\sigma_\epsilon}^2=\ang{A_\epsilon^{-1}\xi}{\xi}=\ang{A_\epsilon n}{n}$,
horizontality gives
\[
 2q^*g_\epsilon=da^2+db^2+\ang{A_\epsilon n}{n}\,ds^2,
\]
which yields \eqref{eq:motion}. For $\epsilon=0$, $n\equiv n_0$ and
$O(s)=e^{-s\widehat n_0}$. Hence $q=(\gamma_1(2a+b),\gamma_2(a+2b))$
parametrizes the flat torus $\Gamma_{n_0}\times\Gamma_{n_0}$ locally, since the
linear change of parameters has determinant $3$.
\end{proof}

\begin{lemma}\label{le:zero}
For small $|\epsilon|$, $\sec_{g_\epsilon}\ge0$ and its zero set is
\[
 \Z_\epsilon=\{\Pi_\epsilon(p,n):(p,[n])\in\F\}.
\]
It is a compact submanifold of codimension four, and the Hessian
of $\sec_{g_\epsilon}$ is positive definite in the normal directions. The fiber $\Gr(T_pM)$ is transverse to $\Z_\epsilon$
at $\Pi_\epsilon(p,n)$ precisely when $p_1\ne\pm p_2$.
\end{lemma}

\begin{proof}
For $\Pi\in\Gr(T_pM)$ choose a local $g_{\rd}$-orthonormal frame $u,v$ of
$P=C_\epsilon^{-1}\Pi$. Put
\[
 \omega_i=\ang{p_i}{u_i\times v_i},\qquad B=\V_p^*u\times\V_p^*v,\qquad
 \Omega=(\omega_1,\omega_2,B).
\]
As for the Cheeger--M\"uter metric \cite{Che,Mue}
(\emph{cf.}~\cite[Proposition~B.1 and Corollary~B.2]{BH}), consider the
horizontal lifts $\widetilde u,\widetilde v$ in \eqref{eq:metric}.
The spheres contribute $\sum_i|u_i\times v_i|^2=\omega_1^2+\omega_2^2$ to
the curvature numerator. Under $\bigwedge^2\R^3\simeq\R^3$, the group contribution is a quadratic form in
\[
 (-A_\epsilon\V_p^*u)\times(-A_\epsilon\V_p^*v)
 =(\det A_\epsilon)A_\epsilon^{-1}B .
\]
At $\epsilon=0$ it is $|B|^2/4$ by bi-invariance, so it is at least
$c|B|^2$ for small $|\epsilon|$. As
$|\widetilde u|_{\widetilde g_\epsilon}^2=g_{\rd}(C_\epsilon u,u)$ and likewise for $v$,
the lifted area is uniformly bounded. O'Neill's formula \cite[Corollary~1]{ON} gives
\begin{equation}\label{eq:oneill}
 \sec_{g_\epsilon}(\Pi)=2\sec_{2g_\epsilon}(\Pi)
 \ge\frac{2(\omega_1^2+\omega_2^2+c|B|^2)}
 {|\widetilde u\wedge\widetilde v|_{\widetilde g_\epsilon}^2}
 \ge c_*|\Omega|^2\qquad(c_*>0).
\end{equation}

If $\sec_{g_\epsilon}(\Pi)=0$, the projections of $P$ have rank at most one
since $\omega_i=0$. Let $\ell_i$ be their images. Since
$P\subset\ell_1\times\ell_2$ and $2=\dim P\le\dim\ell_1+\dim\ell_2\le2$,
$P$ is the product of two lines. In a product basis the condition $B=0$
says precisely that the lines $p_1\times\ell_1$ and $p_2\times\ell_2$ coincide.
Thus, for either unit vector $n$ on the common line,
\[
 [n]=\V_p^*(C_\epsilon^{-1}\Pi),\qquad
 P=\Span\{(n\times p_1,0),(0,n\times p_2)\}.
\]
For a local section $u$ of $P$ with $u_1\ne0$, the first formula reads
$[n]=[p_1\times u_1]$. Thus $[n]$ depends smoothly on $\Pi$ even at $p_1=\pm p_2$. Conversely, each $\Pi_\epsilon(p,n)$ has zero curvature by
Lemma~\ref{le:flats}. Hence $(p,[n])\mapsto\Pi_\epsilon(p,n)$ embeds $\F$ as
$\Z_\epsilon$, of codimension $8-4=4$.

At a zero plane take $u=(r_1,0)$ and $v=(0,r_2)$. Dots denote derivatives
along a curve of planes at $t=0$. At fixed $p$, the identification
$T_P\Gr(T_pM)=\operatorname{Hom}(P,P^\perp)$ gives
\[
 \dot u=(a n,-y n),\qquad \dot v=(x n,b n)
 \qquad(a,b,x,y\in\R).
\]
Here $\V_p^*u=\V_p^*v=n$, $\V_p^*\dot u=-a r_1+y r_2$ and
$\V_p^*\dot v=-x r_1-b r_2$. Thus
\[
 \dot\Omega=\big(x,y,(\V_p^*\dot u)\times n+n\times(\V_p^*\dot v)\big)
 =\big(x,y,(x-a)p_1+(y+b)p_2\big).
\]
The rank at fixed $p$ is $2+\dim\Span\{p_1,p_2\}$. When
$p_1=\pm p_2$ it drops to three. To supply the missing direction, rotate
only $(p_1,r_1)$ with angular velocity $\eta\perp n$.
Both $\omega_i$ stay zero and
\[
 B(t)=(e^{t\widehat\eta}n)\times n,\qquad
 \dot B=(\eta\times n)\times n=-\eta .
\]
Taking $0\ne\eta\perp p_1$ as well gives a fourth independent
direction. Since $\Omega$ vanishes on $\Z_\epsilon$ of codimension four,
$\ker d\Omega_\Pi=T_\Pi\Z_\epsilon$. Hence the fiber is transverse precisely
when the rank at fixed $p$ is four.
Finally, by \eqref{eq:oneill}, $\sec_{g_\epsilon}-c_*|\Omega|^2$ has a minimum at $\Pi$, so
\[
 \Hess_\Pi(\sec_{g_\epsilon})(\dot\Pi,\dot\Pi)
 \ge 2c_*|d\Omega_\Pi(\dot\Pi)|^2 .\qedhere
\]
\end{proof}

\section{The second variation}\label{sec:variation}

Let $g=g_\epsilon$ and $g_t=g+th+t^2k$, where $h,k$ are symmetric
$2$-tensors depending smoothly on $\epsilon$. For fixed $\Pi\in\Gr(TM)$,
let $K_j(\Pi):=[t^j]\sec_{g_t}(\Pi)$ denote the coefficient of $t^j$ in
the Taylor expansion at $t=0$. In particular,
\[
 K_0=\sec_g,\qquad K_1=\delta\sec_g[h]:=\left.\frac{d}{dt}\right|_0\sec_{g+th}.
\]

\subsection*{Minimization near the zero set}
Assume $K_1=0$ on $\Z_\epsilon$. Let $\Pi(t)$ be a smooth curve in
$\Gr(TM)$ through $\Pi\in\Z_\epsilon$ with velocity $\dot\Pi$ at $t=0$.
In local coordinates the only term involving
$\Pi''(0)$ is $\tfrac12 dK_0(\Pi)[\Pi''(0)]$, which vanishes since $K_0$ is
minimal at $\Pi$. Thus Taylor's formula gives
\[
 [t^2]\sec_{g_t}(\Pi(t))
 =K_2(\Pi)+dK_1(\dot\Pi)+\tfrac12\Hess_\Pi K_0(\dot\Pi,\dot\Pi).
\]
Denote this coefficient by $Q_\Pi(\dot\Pi)$. Differentiating $K_1=0$
and $dK_0=0$ along $T\in T_\Pi\Z_\epsilon$ gives
\[
 dK_1(T)=0,\qquad \Hess_\Pi K_0(T,\cdot)=0
 \quad\Longrightarrow\quad Q_\Pi(\dot\Pi+T)=Q_\Pi(\dot\Pi).
\]
Thus for any complement $E$ of $T_\Pi\Z_\epsilon$ in $T_\Pi\Gr(TM)$,
\[
 \B_g(h,k)(\Pi):=\min_{\dot\Pi\in T_\Pi\Gr(TM)}Q_\Pi(\dot\Pi)
 =\min_{X\in E}Q_\Pi(X).
\]
By Lemma~\ref{le:zero}, the quadratic part is positive definite on $E$,
so $Q_\Pi|_E$ has a unique minimizer.

Choose a small open normal tube about $\Z_0$ for an auxiliary metric on
$\Gr(TM)$. The diffeomorphism $C_\epsilon C_0^{-1}$ sends $\Z_0$ to
$\Z_\epsilon$ and the normal disk at $\Pi_0(p,n)$ to a disk $D$ transverse to
$\Z_\epsilon$ at $\Pi=\Pi_\epsilon(p,n)$. Use the induced coordinates $z$
centered at $\Pi$ to identify $E=T_\Pi D$ with $\R^4$. Write $\Phi(z,t)$ for
$\sec_{g_t}|_D$ and set
\[
 H=\nabla_z^2\Phi(0,0),\qquad \ell=\nabla_z\partial_t\Phi(0,0).
\]
In these coordinates $dK_1(X)=\ell^T X$ and, since $dK_0(\Pi)=0$,
$\Hess_\Pi K_0(X,X)=X^T H X$. Thus $Q_\Pi$ is minimized where
$HX+\ell=0$, and
\begin{equation}\label{eq:value}
 \B_g(h,k)(\Pi)=Q_\Pi(-H^{-1}\ell)=K_2(\Pi)-\tfrac12\ell^T H^{-1}\ell .
\end{equation}

To pass from velocities to planes, note that the disks depend smoothly on
their centers in $\Z_0$ and on $\epsilon$. Since $H>0$ and $\Z_0$ is compact,
$\nabla_z^2\Phi$ remains positive definite for uniformly small $|z|,|\epsilon|,|t|$.
The implicit function theorem gives a smooth solution $z(t)$ of
$\nabla_z\Phi(z(t),t)=0$ with $z(0)=0$. By strict convexity this is the
minimum point on the disk. Differentiation at zero gives
$Hz'(0)+\ell=0$, so the minimizing curve has precisely the velocity found above.
By the definition of $Q_\Pi$,
\[
 \min_z\Phi(z,t)=t^2\B_g(h,k)(\Pi)+O(|t|^3).
\]
The coefficient is smooth in $(p,[n])$ and $\epsilon$. Compactness of $\F$
makes the remainder uniform. On the compact complement of the original tube,
$\sec_{g_t}(C_\epsilon C_0^{-1}\Pi)$ converges uniformly to $\sec_{g_0}(\Pi)>0$
as $(\epsilon,t)\to(0,0)$. The disk minima tend uniformly to zero, so the
global minimum lies in the image of the tube. Taking the minimum over its disks gives
\begin{equation}\label{eq:minimum}
 \min_{\Gr(TM)}\sec_{g_t}=t^2\min_{\Z_\epsilon}\B_g(h,k)+O(|t|^3).
\end{equation}

For $\tau\in\R$ and a symmetric $2$-tensor $S$, the perturbation $t^2S$ enters
the quadratic coefficient only through the first variation at $g$. Thus
\[
 \sec_{g_{\tau t}+t^2S}
 =K_0+\tau tK_1+t^2\big(\tau^2K_2+\delta\sec_g[S]\big)+O(|t|^3).
\]
Thus $H$ is unchanged and $\ell$ is replaced by $\tau\ell$. By \eqref{eq:value}, on $\Z_\epsilon$ we have
\begin{equation}\label{eq:scaling}
 \B_g(\tau h,\tau^2 k+S)
 =\tau^2K_2+\delta\sec_g[S]-\tfrac12(\tau\ell)^TH^{-1}(\tau\ell)
 =\tau^2\B_g(h,k)+\delta\sec_g[S] .
\end{equation}

\subsection*{First variation on a flat}
For a metric $\bar g$ write $\Rm_{\bar g}(U,V,Z,T)=\bar g(R^{\bar g}(U,V)Z,T)$,
where $R^{\bar g}(U,V)=[\bar\nabla_U,\bar\nabla_V]-\bar\nabla_{[U,V]}$.
For commuting $U,V$, Koszul's formula gives
\[
 \bar g(\bar\nabla_VV,U)=V[\bar g(U,V)]-\tfrac12 U[\bar g(V,V)],\qquad
 \bar g(\bar\nabla_UV,U)=\tfrac12 V[\bar g(U,U)].
\]
Applying $U$ to the first identity and $V$ to the second and subtracting, we get
\begin{equation}\label{eq:product-rule}
 \begin{aligned}
 \Rm_{\bar g}(U,V,V,U)
 &=UV[\bar g(U,V)]-\tfrac12 U^2[\bar g(V,V)]-\tfrac12 V^2[\bar g(U,U)]\\
 &\quad+|\bar\nabla_UV|_{\bar g}^2-\bar g(\bar\nabla_UU,\bar\nabla_VV).
 \end{aligned}
\end{equation}
Take $\bar g=g+tS$ and $U=X$, $V=Y$ on a flat of Lemma~\ref{le:flats}.
The last two terms are $O(t^2)$ since $X,Y$ are parallel for $g$.
The curvature numerator vanishes at $t=0$, so the derivative of the
denominator does not enter. Since $|X\wedge Y|_g^2=g(X,X)$ by \eqref{eq:motion}, we obtain
\begin{equation}\label{eq:flat}
 2g(X,X)\,\delta\sec_g[S]=2XY[S(X,Y)]-X^2[S(Y,Y)]-Y^2[S(X,X)] .
\end{equation}

For $u\in T_pM$ put $L_i=p_i\times u_i$. By \eqref{eq:metric},
\begin{equation}\label{eq:L}
 2V_a^\flat(C_\epsilon u)=\ang{a}{L_1+L_2},\qquad
 2J_a^\flat(C_\epsilon u)=\ang{a}{L_1-L_2}.
\end{equation}
In particular, $p_i\times r_i=n$ gives
\begin{equation}\label{eq:duals}
 V_a^\flat(X)=-J_a^\flat(Y)=\ang{a}{n},\qquad
 V_a^\flat(Y)=J_a^\flat(X)=0 .
\end{equation}
As $p_1+p_2\perp n$, \eqref{eq:tensors} gives $h_v|_{T\Sigma}=0$ on each
flat $\Sigma$. Hence $\delta\sec_g[h_v]=0$ on $\Z_\epsilon$ by \eqref{eq:flat}.

\begin{proposition}\label{pr:axis}
For every $v\in\R^3$ and every zero plane $\Pi=\Pi_0(p,n)$ of $g_0$,
\[
 \B_{g_0}(h_v,k_v)(\Pi)\ge\tfrac1{12}\ang{v}{n}^2 .
\]
\end{proposition}

\subsection*{Lifting the deformation}
For the rest of this section let $\epsilon=0$, $g_t=g_0+th_v+t^2k_v$
and $G=\widetilde g_0$. To apply O'Neill's formula we lift $2g_t$ to a metric
$G_t$ on $M\times\SO$. We choose its first variation to depend only on the
sphere components of the tangent vectors. At $(p,O)$ put
\begin{equation}\label{eq:tilh}
 \tilh(Z,Z)=\sum_{i\ne j}\ang{p_i}{L_j}\ang{Ov}{L_i},
 \qquad Z=(u,\dot O),\quad L_i=p_i\times u_i .
\end{equation}
For $G$-horizontal $Z$, let $B_Z$ be the vertical vector satisfying
$G(B_Z,W)=\tilh(Z,W)$ for all vertical $W$.

\begin{lemma}\label{le:lift}
There are metrics $G_t=G+t\tilh+t^2\tilk+O(t^3)$ inducing $2g_t$ under $\pi$ with
\[
 \tilk(Z,Z)=2k_v(d\pi Z,d\pi Z)+|B_Z|_G^2\qquad(Z\text{ horizontal for }G).
\]
\end{lemma}

\begin{proof}
For $G$-horizontal $Z$, we have $d\pi Z=C_0(O^{-1}u)$ at $O^{-1}p$.
Applying \eqref{eq:L} there and rotating back by $O$, we obtain
\[
 \begin{aligned}
 2h_v(d\pi Z,d\pi Z)
 &=\tfrac12\ang{p_1+p_2}{L_1+L_2}\ang{Ov}{L_1+L_2}\\
 &\quad-\tfrac12\ang{p_1+p_2}{L_1-L_2}\ang{Ov}{L_1-L_2}
 =\tilh(Z,Z),
 \end{aligned}
\]
since $p_i\perp L_i$. For $W\in\ker d\pi$ we complete the square in the vertical directions by setting
\[
 G_t(Z+W,Z+W)=2g_t(d\pi Z,d\pi Z)+|W+tB_Z|_{G+t\tilh}^2 .
\]
For small $|t|$ this defines a metric. The minimum over $W$ occurs at
$W=-tB_Z$, so $Z-tB_Z$ is the $G_t$-horizontal lift of $d\pi Z$ and
the quotient metric is $2g_t$. The linear term is
$\tilh(Z,Z)+2G(B_Z,W)+\tilh(W,W)=\tilh(Z+W,Z+W)$.
Taking $W=0$ gives the asserted quadratic term.
\end{proof}

Fix $\Pi=\Pi_0(p,n)$. Parametrize $\Gamma_n$ by $e(x)$ with $e'=n\times e$.
Near $(p,I)$ take coordinates
\[
 p_i=(\cos z_i)e(x_i)+(\sin z_i)n,\qquad O=\exp(\widehat\omega).
\]
On the lifted flat $\widetilde q$ of Lemma~\ref{le:flats},
$z_1=z_2=0$ and $\omega=-(a+b)n$. Its coordinate fields and the two
unit normals in the sphere factors are
\[
 U_1=\widetilde q_a=\partial_{x_1}-\partial_n^\omega,\qquad
 U_2=\widetilde q_b=\partial_{x_2}-\partial_n^\omega,\qquad N_i=\partial_{z_i},
\]
where $\partial_n^\omega$ denotes differentiation in $\omega$ along $n$.
We use the coordinate expressions on the right to extend these fields
off the flat, so they commute throughout the chart.
Along $\widetilde q$ all four fields are $G$-parallel, since the $N_i$
are constant in $\R^3$ and the group component of each $U_i$ is the
velocity of $O(s)$. On this flat put
\[
 \theta=x_2-x_1,\qquad w=\cos\theta,\qquad \chi=\ang{v}{n},\qquad
 F(\theta)=\tfrac12\chi(1-\cos\theta).
\]
Thus $U_1\theta=-1$, $U_2\theta=1$ and $F+F''=\chi/2$.

\begin{lemma}\label{le:mixed}
Along the lifted flat, with $\nabla^t$ the connection of $G_t$, we have
\begin{equation}\label{eq:connection}
 [t]\nabla^t_{U_i}U_i=-F''N_j\quad(i\ne j),\qquad
 [t]\nabla^t_{U_1}U_2=\tfrac12(F''-F)(N_1+N_2).
\end{equation}
In particular,
\begin{equation}\label{eq:mixed}
 [t]R^{G_t}(U_1,U_2)U_2=F'N_2,\qquad
 [t]R^{G_t}(U_2,U_1)U_1=-F'N_1 .
\end{equation}
\end{lemma}

\begin{proof}
Along $\widetilde q$, $\ang{Ov}{n}=\chi$ and $p_i\times dp_i=n\,dx_i-r_i\,dz_i$.
Polarizing \eqref{eq:tilh} gives $2\tilh(U_i,\cdot)=-\chi\ang{p_i}{r_j}dz_j$
for $i\ne j$, that is,
\[
 \tilh(U_1,\cdot)=F'\,dz_2,\qquad \tilh(U_2,\cdot)=-F'\,dz_1 .
\]
We also need the derivative of $\tilh(U_1,U_2)$ off the flat.
Since $p_i\times\partial_{x_i}p_i=n-(\sin z_i)p_i$, throughout the chart we have
\[
 2\tilh(U_1,U_2)=\sum_{i\ne j}(\sin z_i-\ang{p_i}{p_j}\sin z_j)
                       \ang{Ov}{n-(\sin z_i)p_i}.
\]
On the flat the first factor vanishes and the second equals $\chi$, whence
$d[\tilh(U_1,U_2)]=F(dz_1+dz_2)$. Also $\tilh(U_i,U_i)\equiv0$ throughout the chart.

Test Koszul's formula against a field $T$ with constant coordinate components.
Since $\nabla^0_{U_i}U_j=0$ on the flat, the derivative of the metric in the
pairing on the left contributes nothing, and
\[
 2G\big([t]\nabla^t_{U_i}U_j,T\big)
 =U_i[\tilh(U_j,T)]+U_j[\tilh(U_i,T)]-T[\tilh(U_i,U_j)] .
\]
For $i=1$, $j=2$ the right-hand side is
$F''dz_1(T)+F''dz_2(T)-F(dz_1+dz_2)(T)$. For $i=j$ the last term vanishes.
This gives \eqref{eq:connection}.

In differentiating
$\nabla^t_{U_1}\nabla^t_{U_2}U_2$, the variation of the outer connection
acts on $\nabla^0_{U_2}U_2=0$. The same argument applies to $\nabla^t_{U_2}\nabla^t_{U_1}U_2$.
Since $N_1,N_2$ are parallel along the flat,
\[
 [t]R^{G_t}(U_1,U_2)U_2
 =F'''N_1-\tfrac12(F'''-F')(N_1+N_2)=F'N_2
\]
by $F'''=-F'$. Interchanging the indices replaces $\theta$ by $-\theta$, giving the second identity.
\end{proof}

\subsection*{Moving the plane}
Let $U(t),V(t)$ be smooth curves of vectors at $(p,I)$ starting at $U_1,U_2$.
Set $\alpha=dz_2(\dot U)$ and $\beta=dz_1(\dot V)$, with dots denoting
derivatives at $t=0$. Consider the coefficient of $t^2$ in
$\Rm_{G_t}(U,V,V,U)$. By the curvature symmetries, the terms linear in
both the metric variation and the velocity of the frame sum to
\[
 2[t]\big\{\Rm_{G_t}(U_1,U_2,U_2,\dot U)
          +\Rm_{G_t}(U_2,U_1,U_1,\dot V)\big\}
 =2F'(\alpha-\beta)
\]
by \eqref{eq:mixed}. Here $R^G(U_1,U_2)=0$ since the two vectors project to
dependent vectors in each factor. Thus differentiating the metric in the
curvature pairing contributes nothing.

With the metric fixed, the two sphere areas $(dx_i\wedge dz_i)(U,V)$
are $t\beta+O(t^2)$ and $-t\alpha+O(t^2)$. Both group components start
at $-n$, so bi-invariance gives
\[
 [t^2]\Rm_G(U,V,V,U)=\alpha^2+\beta^2+
 \tfrac14|n\times d\omega(\dot U-\dot V)|^2 .
\]
Only the velocities enter, since all three areas vanish at $t=0$.
Dropping the last square gives
\begin{equation}\label{eq:movement}
 \begin{aligned}
 [t^2]\Rm_{G_t}(U,V,V,U)
 &\ge [t^2]\Rm_{G_t}(U_1,U_2,U_2,U_1)+\alpha^2+\beta^2+2F'(\alpha-\beta)\\
 &= [t^2]\Rm_{G_t}(U_1,U_2,U_2,U_1)
       +(\alpha+F')^2+(\beta-F')^2-2(F')^2 .
 \end{aligned}
\end{equation}

\begin{lemma}\label{le:fixed}
For the fixed pair $U_1,U_2$,
\[
 [t^2]\Rm_{G_t}(U_1,U_2,U_2,U_1)=2(F')^2+\tfrac18\chi^2 .
\]
\end{lemma}

\begin{proof}
Put $Z=U_1+U_2$. Since $2V_v^\flat(d\pi U_i)=\chi$, Lemma~\ref{le:lift} gives
\[
 \tilk(U_i,U_j)=\tfrac12\chi^2 f(w)+G(B_{U_i},B_{U_j}).
\]
For a vertical vector $W_\xi=(\V_p\xi,\widehat\xi O)$ we have
\[
 G(W_\xi,W_\eta)=\ang{(3I-p_1p_1^T-p_2p_2^T)\xi}{\eta},\qquad
 2G(B_{U_i},W_\xi)=\chi\ang{p_i-wp_j}{\xi}\quad(i\ne j),
\]
using $p_j\times(\xi\times p_j)=\xi-\ang{\xi}{p_j}p_j$ in \eqref{eq:tilh}.
Both pairings are invariant under a common rotation of $p_1,p_2,\xi,\eta$
about $n$. Thus $\tilk(U_i,U_j)$ depends only on $\theta$.
Since $U_1\theta=-1$ and $U_2\theta=1$, the derivative terms in
\eqref{eq:product-rule} at order two give
\[
 -\tfrac12\big(\tilk(U_1,U_1)+2\tilk(U_1,U_2)+\tilk(U_2,U_2)\big)''
 =-\tfrac12\big(\tilk(Z,Z)\big)'' .
\]
In \eqref{eq:connection} the two diagonal terms
are orthogonal and the mixed term has squared norm
$\tfrac12(F''-F)^2$. Hence
\[
 [t^2]\Rm_{G_t}(U_1,U_2,U_2,U_1)
 =-\tfrac12(\tilk(Z,Z))''+\tfrac12(F''-F)^2 .
\]

To recover the $2(F')^2$ lost in \eqref{eq:movement}, it suffices to arrange that
$\tilk(Z,Z)=-2F^2$. Adding the pairings with $W_\xi$ and using
$(3I-p_1p_1^T-p_2p_2^T)(p_1+p_2)=(2-w)(p_1+p_2)$ gives
\[
 G(B_Z,W_\xi)=F\ang{p_1+p_2}{\xi}
 =\frac{F}{2-w}\,G(W_{p_1+p_2},W_\xi),
 \qquad |B_Z|_G^2=\frac{2(1+w)}{2-w}F^2 .
\]
This explains the choice of $f$ in \eqref{eq:tensors}. Indeed,
\begin{equation}\label{eq:choice}
 \tfrac12\tilk(Z,Z)+F^2
 =\chi^2 f(w)+\frac{3F^2}{2-w}
 =\chi^2\left(f(w)+\frac{3(1-w)^2}{4(2-w)}\right)=0 .
\end{equation}
It follows that the coefficient is
\[
 (F^2)''+\tfrac12(F''-F)^2=2(F')^2+\tfrac12(F''+F)^2
 =2(F')^2+\tfrac18\chi^2 .\qedhere
\]
\end{proof}

\begin{proof}[Proof of Proposition~\ref{pr:axis}]
First keep $p$ fixed. For a smooth curve $\Pi(t)$ in $\Gr(T_pM)$ through
$\Pi$, choose a frame starting at $d\pi U_1,d\pi U_2$. Its $G_t$-horizontal
lifts $U(t),V(t)$ at $(p,I)$ start at $U_1,U_2$.
Their velocities include the change of horizontal space in Lemma~\ref{le:lift},
which is allowed in \eqref{eq:movement}.
By \eqref{eq:movement} and Lemma~\ref{le:fixed} the curvature numerator
has quadratic coefficient at least $\chi^2/8$. Its constant and linear
terms vanish by the product structure and \eqref{eq:mixed}.
Since $|U_1\wedge U_2|_G^2=2\cdot2-1^2=3$, O'Neill's formula for $2g_t$ gives
\[
 \Rm_{G_t}(U,V,V,U)\le\tfrac12|U\wedge V|_{G_t}^2\sec_{g_t}(\Pi(t))
 =\tfrac32 t^2Q_\Pi(\dot\Pi)+O(|t|^3).
\]
Comparing the quadratic terms gives $Q_\Pi(\dot\Pi)\ge\tfrac23\cdot\tfrac18\chi^2=\chi^2/12$.

If $p_1\ne\pm p_2$, Lemma~\ref{le:zero} gives
$T_\Pi\Gr(TM)=T_\Pi\Gr(T_pM)\oplus T_\Pi\Z_0$. Thus minimizing over $T_\Pi\Gr(T_pM)$ gives $\B_{g_0}(h_v,k_v)(\Pi)$.
If $p_1=\pm p_2$, replace $p_2$ by $e^{s\widehat n}p_2$ for small $s\ne0$.
The points are now noncollinear with the same normal $n$.
Let $s\to0$ and use continuity in \eqref{eq:value}.
\end{proof}

\section{Proof of Theorem~\ref{th:main}}\label{sec:positive}

At $\epsilon=0$, the bound in Proposition~\ref{pr:axis} is sharp on
every torus $\Gamma_n\times\Gamma_n$ with $n\perp v$. Indeed, put
$g_t=g_0+th_v+t^2k_v$. All four one-forms in \eqref{eq:tensors} annihilate
the tangent bundle of the torus by \eqref{eq:duals}. For ambient fields $X,Y$
tangent along the torus, the product rule gives
\[
 (g_t-g_0)(X,\cdot)=0,\qquad d[(g_t-g_0)(X,Y)]=0
 \qquad\text{on }\Gamma_n\times\Gamma_n .
\]
By Koszul's formula $\nabla_X^{g_t}Y=\nabla_X^{g_0}Y$ there, since
$\nabla_X^{g_0}Y$ is tangent. Thus the torus remains totally geodesic and flat.
The constant curve of planes gives $Q_\Pi(0)=0$, so $\B_{g_0}(h_v,k_v)=0$
on its tangent planes. By \eqref{eq:scaling} and \eqref{eq:flat}, changing
$k_v$ adds a divergence on the flat torus. Its integral is zero, so the
new coefficient cannot be positive everywhere on the torus.

For $\epsilon\ne0$ the normal $n$ can vary along a flat.
Take $v=(\sqrt2,1,0)$ and $d=(2\sqrt2,-1,0)$ as in \eqref{eq:family}. For $n=(x,y,z)\in S^2$ put
$\chi(n)=\ang{v}{n}$ and $\psi(n)=\ang{d}{n}$. Then
\[
 W(n)=(An)\times n=(-xy,x^2-z^2,yz),\qquad
 W\psi=\ang{d}{W}=z^2-x^2-2\sqrt2\,xy=1-\chi^2 .
\]
Consequently
\begin{equation}\label{eq:W2}
 W^2(\psi^2)=2(1-\chi^2)^2-4\chi\psi\,W\chi .
\end{equation}
In particular, $W^2(\psi^2)=2$ wherever the lower bound in
Proposition~\ref{pr:axis} vanishes.

Set $S=(J_d^\flat)^2$. On the flat of Lemma~\ref{le:flats},
\eqref{eq:duals} gives $S(X,X)=S(X,Y)=0$ and $S(Y,Y)=\psi(n(s))^2$.
Since $s=a+b$, the field $X=q_a+q_b$ acts on functions of $s$ as
$2\,d/ds$. Using $n'=\epsilon W(n)$ twice, we find
\[
 X^2[S(Y,Y)]=4\frac{d^2}{ds^2}\psi(n(s))^2=4\epsilon^2 W^2(\psi^2)(n(s)).
\]
By \eqref{eq:flat} and \eqref{eq:motion}, at $\Pi_\epsilon=\Pi_\epsilon(p,n)$,
\[
 \delta\sec_{g_\epsilon}[-S](\Pi_\epsilon)
 =\frac{X^2[S(Y,Y)]}{2g_\epsilon(X,X)}
 =\frac{2\epsilon^2}{1+2\ang{A_\epsilon n}{n}}\,W^2(\psi^2).
\]
Applying \eqref{eq:scaling} with $\tau=\epsilon$ gives
\begin{equation}\label{eq:limit}
 \begin{aligned}
 \frac{\B_{g_\epsilon}(\epsilon h_v,\epsilon^2k_v-\lambda S)(\Pi_\epsilon)}
      {\epsilon^2}
 &=\B_{g_\epsilon}(h_v,k_v)(\Pi_\epsilon)
  +\frac{2\lambda W^2(\psi^2)}{1+2\ang{A_\epsilon n}{n}}\\
 &\xrightarrow{\epsilon\to0}\B_{g_0}(h_v,k_v)(\Pi_0)
      +\frac{2\lambda}{3}W^2(\psi^2)
 \ge\frac{\chi^2}{12}+\frac{2\lambda}{3}W^2(\psi^2).
 \end{aligned}
\end{equation}
The convergence is uniform on the compact space $\F$ by \eqref{eq:value}.
The inequality follows from Proposition~\ref{pr:axis}.

By \eqref{eq:W2}, $W^2(\psi^2)>0$ on a neighborhood of $\{\chi=0\}$.
On its compact complement $\chi^2$ has a positive minimum and $W^2(\psi^2)$
is bounded. Thus for any sufficiently small fixed $\lambda>0$ the last
expression in \eqref{eq:limit} has a positive minimum $4b$ on $S^2$.
Uniform convergence now gives, for all sufficiently small $\epsilon>0$,
\[
 \min_{\Z_\epsilon}\B_{g_\epsilon}(\epsilon h_v,\epsilon^2k_v-\lambda S)
 \ge 3b\epsilon^2 .
\]
Since $\delta\sec_{g_\epsilon}[h_v]=0$ on $\Z_\epsilon$, \eqref{eq:minimum} gives, with $C>0$ independent of $\epsilon,t$,
\[
 \min_{\Gr(TM)}\sec_{g_{\epsilon,t}}
 \ge t^2(3b\epsilon^2-C|t|)\ge b\epsilon^2t^2
 \qquad\text{if } |t|<(2b/C)\epsilon^2 .
\]
This proves Theorem~\ref{th:main} with $c=2b/C$.\hfill$\square$

\section{An explicit metric}\label{sec:example}

For $0<\lambda\le1/512$ the lower bound in \eqref{eq:limit} is at least $\lambda$.
Indeed, using $x^2+y^2+z^2=1$ we find
\[
 \psi\,W\chi=(\psi-\chi)(1-2z^2)+\chi(3-\chi^2-4z^2).
\]
Since $|\psi-\chi|\le|d-v|=\sqrt6$, \eqref{eq:W2} gives
\[
 \frac{\chi^2}{16\lambda}+\tfrac12 W^2(\psi^2)
 =\frac{\chi^2}{16\lambda}+(1-\chi^2)^2-2\chi\psi\,W\chi
 \ge 1+24\chi^2-2\sqrt6\,|\chi|\ge\tfrac34 .
\]
Set $\lambda=1/512$, $\epsilon=r$ and $t=r^3$ in \eqref{eq:family}.
For $X\in T_pM$ let $u=C_r^{-1}X$ and write
\[
 \xi+\eta=p_1\times u_1,\qquad \xi-\eta=p_2\times u_2,\qquad
 \Lambda=I+2A_r=\left(\begin{smallmatrix}3&0&2r\\0&3&0\\2r&0&3\end{smallmatrix}\right).
\]
Since $\V_p^*u=2\xi$, the identity $X=C_r u$ becomes
\[
 X=\big((\Lambda\xi+\eta)\times p_1,(\Lambda\xi-\eta)\times p_2\big),
 \qquad \xi+\eta\perp p_1,\quad \xi-\eta\perp p_2 .
\]
These conditions determine $\xi,\eta$ uniquely since $C_r$ is invertible.
By \eqref{eq:metric} and \eqref{eq:L},
\[
 g_r(X,X)=\ang{\Lambda\xi}{\xi}+|\eta|^2,\qquad
 V_a^\flat(X)=\ang{a}{\xi},\qquad J_a^\flat(X)=\ang{a}{\eta}.
\]
Substitution in \eqref{eq:family} gives
\begin{equation}\label{eq:explicit}
 \begin{aligned}
 g_{r,r^3}(X,X)
 &=\ang{\Lambda\xi}{\xi}+|\eta|^2
 +r^4\big(\ang{p_1+p_2}{\xi}\ang{v}{\xi}-\ang{p_1+p_2}{\eta}\ang{v}{\eta}\big)\\
 &\quad+r^8 f(w)\ang{v}{\xi}^2-\tfrac{r^6}{512}\ang{d}{\eta}^2 .
 \end{aligned}
\end{equation}
Since $\epsilon^2t^2=r^8$ and $|t|^3=r^9$, \eqref{eq:minimum} and \eqref{eq:limit} give
\[
 \lim_{r\downarrow0}\frac{1}{r^8}\min_{\Gr(TM)}\sec_{g_{r,r^3}}
 =\min_{(p,[n])\in\F}
 \left\{\B_{g_0}(h_v,k_v)(\Pi_0(p,n))+\frac{W^2(\psi^2)(n)}{768}\right\}
 \ge\frac1{512}.
\]
We leave it to interested readers to verify the explicit range in the estimate
\[
 \min_{\Gr(TM)}\sec_{g_{r,r^3}}>\frac{r^8}{7680}
 \qquad(0<r\le 2^{-2^{200}}).
\]

\medskip
\begin{samepage}
\noindent\textbf{Acknowledgements.}
We are very grateful to Jiankun Hou and Le Kuai for helpful discussions
on this work. This work was supported in part by the National Key R\&D
Program of China (2025YFA1017500) and by the National Natural Science
Foundation of China (grants 12361141813 and 12425107).
\par\nobreak
\medskip
\noindent\textbf{AI Disclosure.}
The paper was motivated by seeking for the desired metric via a 2nd variational
deformation after the paper of~\cite{BH}. ChatGPT was used in the preparation of this work.
The authors take full responsibility for the content of this paper.

\end{samepage}


\begin{thebibliography}{M\"ut87}
\bibitem[BH26]{BH}
S. Brendle, P.-K. Hung. \emph{A metric on $S^2\times S^2$ with positive sectional curvature.}
\href{https://arxiv.org/abs/2608.19068v2}{arXiv:2608.19068v2}.

\bibitem[Che73]{Che}
J. Cheeger. \emph{Some examples of manifolds of nonnegative curvature.}
\href{https://doi.org/10.4310/jdg/1214431964}{J. Differential Geom. 8 (1973), 623--628}.

\bibitem[Che71]{Chern}
S.-S. Chern. \emph{Differential geometry: its past and its future.}
In Actes du Congr\`es International des Math\'ematiciens (Nice, 1970),
Tome~1, Gauthier-Villars, Paris (1971),
\href{https://people.math.harvard.edu/~hirolee/pdfs/2014-fall-230a-icm1970-chern-differential-geometry.pdf}{41--53}.

\bibitem[M\"ut87]{Mue}
M. M\"uter. \emph{Kr\"ummungserh\"ohende Deformationen mittels Gruppenaktionen.}
\href{https://www2.math.upenn.edu/~wziller/papers/MueterThesis.pdf}{Dissertation, Universit\"at M\"unster (1987)}.

\bibitem[O'N66]{ON}
B. O'Neill. \emph{The fundamental equations of a submersion.}
\href{https://doi.org/10.1307/mmj/1028999604}{Michigan Math. J. 13 (1966), 459--469}.

\bibitem[Yau82]{Yau}
S.-T. Yau. \emph{Problem section.} In Seminar on Differential Geometry
(S.-T. Yau, ed.), Ann. of Math. Stud. 102, Princeton University Press,
Princeton, NJ (1982), \href{https://doi.org/10.1515/9781400881918-035}{669--706}.
\end{thebibliography}
\end{document}